\documentclass[12pt]{article}
\usepackage[T1]{fontenc}
\usepackage[utf8]{inputenc}
\usepackage{lmodern}
\usepackage{amsmath,amssymb}
\usepackage{microtype}

\usepackage[a4paper,margin=1in]{geometry}
\newcommand{\const}{\mathrm{const}}

\begin{document}

\begin{center}
{\bfseries Some Extensions of V.\,I. Yudovich's Estimates\\
in Hydrodynamic Theory}\\[4mm]
{\bfseries Maria Rosaria Formica$^1$, Eugene Ostrovsky$^2$, and Leonid Sirota$^3$}
\end{center}

\noindent
1. Universit\`a degli Studi di Napoli ``Parthenope'', Via Generale Parisi 13,\\
Palazzo Pacanowsky, 80132 Naples, Italy.\\
E-mail: mara.formica@uniparthenope.it\\
2. Department of Mathematics and Statistics, Bar-Ilan University,\\
52900 Ramat Gan, Israel.\\
E-mail: eugostrovsky@gmail.com\\
3. Sapir Academic College, Israel.\\
E-mail: sirota3@bezeqint.net

\vspace{4mm}
\begin{center}
{\bfseries Abstract}
\end{center}
\noindent
We consider non-asymptotic Lebesgue--Riesz operator estimates of the type
arising in V.\,I. Yudovich's work on hydrodynamics. Assuming such estimates,
we derive bounds in Grand Lebesgue spaces and obtain optimized moduli
of continuity from families of H\"older estimates for a fixed operator.
We illustrate the results by explicit moment and tail calculations
and a logarithmic modulus of continuity.

\vspace{4mm}
\begin{center}
{\scshape Keywords and phrases}
\end{center}
\noindent
Hydrodynamic theory; partial differential equations (PDEs); solutions;
estimates; rearrangement-invariant spaces and norms; H\"older continuity;
modulus of continuity; domains; optimization; examples; Lebesgue--Riesz
spaces and norms; Grand Lebesgue spaces (GLS); Chernoff-type estimates;
tail bounds.

\vspace{4mm}
\section{Statement of the problem, notation, and previous work}

Let $(X,\mathcal{M},\mu)$ be a measure space with a $\sigma$-finite
measure $\mu$. For a real-valued measurable function $f:X\to\mathbb{R}$ and
$p\geq 1$, the classical Lebesgue--Riesz norm is defined by
\begin{equation}\tag{1.1}
||f||_p := \left[ \  \int_X |f(x)|^p \ \mu(dx)   \right]^{1/p}. \
\end{equation}
The corresponding Lebesgue--Riesz space $L_p=L_p(X,\mu)$ consists of all
measurable functions $f:X\to\mathbb{R}$ for which $||f||_p<\infty$.
In what follows, $\mu$ denotes Lebesgue measure, and $X$ is a
nondegenerate measurable subset of $d$-dimensional Euclidean space.

Let $U$ be an operator, not necessarily linear, satisfying
\begin{equation}\tag{1.2}
||Uf||_p \le C_0\frac{p^{\alpha}}{(p-1)^{\beta}}\,||f||_p,\qquad
p\in(1,\infty),\quad C_0>0,\quad \alpha,\beta\geq 0.
\end{equation}
The constant $C_0$ is independent of $p$ and $f$. Estimates with
$\alpha=2$ and $\beta=1$ arise in the elliptic estimates used in
Yudovich's approach to hydrodynamics \cite{Yud 2,Yud 1}; see also
\cite{Yud 0,CrippaStefani}. Here (1.2) is an assumption on $U$, not a
claim that it holds for every hydrodynamic operator.
Operators of this type and their applications have been studied extensively,
particularly in connection with Grand Lebesgue spaces (GLS); see, for example,
\cite{Capone,Ermakov 2,Fiorenza 1,Formica 2,Kozachenko 1,
Kuliev,Liflyand,Ostr Sir Rog,Ostrovsky mono,Umarkhadzhiev}.

We now consider another setting. Let $X$ be a nonempty convex subset of
Euclidean space $\mathbb{R}^m$, equipped with the usual
distance $d(x,y)=||x-y||$. For $\alpha\in(0,1]$, the classical H\"older
space $H(\alpha)$ consists of real-valued functions $f:X\to\mathbb{R}$
with finite seminorm
\begin{equation}\tag{1.3}
||f||_{H(\alpha)} \stackrel{def}{=} \sup_{x \ne y} \left[ \frac{|f(x) - f(y)|}{d^{\alpha}(x,y)} \right].
\end{equation}
A pointwise Morrey--Sobolev inequality is investigated in
\cite{Grey Ercole}.

More generally, let $g:[0,\infty)\to[0,\infty)$ be a nondecreasing
continuous function satisfying $g(0)=0$ and $g(t)>0$ for $t>0$. We introduce the
following generalized H\"older seminorm:
\begin{equation}\tag{1.4}
||f||_{H[g]}  \stackrel{def}{=} \sup_{d(x,y) > 0} \left[ \frac{|f(x) - f(y)|}{ g(d(x,y)) } \right].
\end{equation}

Suppose now that a fixed operator $V$, acting on
functions $f:X\to\mathbb{R}$, satisfies the following bound for every
$\lambda\in(0,1)$ (with the same $V[f]$ on the left for all $\lambda$):
\[
|V[f](x)-V[f](y)| \le C (1 - \lambda)^{-\gamma} \cdot ||f||_p \cdot ||x - y||^{\lambda},
\]
\begin{equation}\tag{1.5}
C,\gamma>0,\qquad p=p(\lambda)=C_2(1-\lambda)^{-q},\quad C_2\geq1,\ q>0.
\end{equation}
More generally, suppose that
\[
|V[f](x)-V[f](y)| \le C_3 \ s(\lambda) \cdot ||f||_p \cdot ||x - y||^{\lambda},
\]
\begin{equation}\tag{1.6}
C_3 \in (0,\infty), \ s = s(\lambda) \in (0,\infty), \ p = p(\lambda) \in [1,\infty).
\end{equation}
For related estimates in fluid dynamics, see Yudovich \cite{Yud 0}
and the work of Crippa and Stefani \cite{CrippaStefani} on localized
Yudovich spaces and velocity moduli of continuity.

\medskip
\noindent\textbf{Our aim is to extend the last two estimates to broader
classes of generating functions in Grand Lebesgue spaces, and to
derive corresponding moduli of continuity.}

\vspace{4mm}
\section{Main result 1: Grand Lebesgue spaces}

We briefly recall some definitions and results from the theory of Grand
Lebesgue spaces; see, for example,
\cite{Capone,Fiorenza 1,Ermakov 2,Formica 2,Kozachenko 1,
Kuliev,Liflyand,Ostr Sir Rog,Ostrovsky mono,Umarkhadzhiev}.
Let $\psi=\psi(p)$, $p\in(A,B)$, where $1\leq A<B\leq\infty$,
be a finite, strictly positive measurable function with
$\inf_{p\in(A,B)}\psi(p)>0$, called a
\emph{generating function}. The Grand Lebesgue space $G\psi(A,B)$
consists of all measurable real-valued functions $f:X\to\mathbb{R}$
with finite norm
\[
||f||_{G\psi(A,B)} \stackrel{def}{=} \sup_{p \in (A,B)} \left\{ \frac{||f||_p}{\psi(p)} \ \right\}.
\]
The resulting spaces are rearrangement-invariant Banach lattices
of measurable functions modulo equality almost everywhere. On
probability spaces, certain choices of $\psi$ yield equivalent norms
to those in exponential Orlicz spaces.
For example, the choice $\psi(p)=\sqrt{p}$, $A=1$, and $B=\infty$
corresponds to the familiar sub-Gaussian moment condition when $\mu$
is a probability measure.

The finiteness of a GLS norm is closely related to the tail behavior of
the corresponding measurable function and can provide bounds on its tail
distribution. More precisely, suppose that
$||f||_{G\psi(A,B)}=K\in(0,\infty)$.
For $t>0$, define the \emph{tail function} of $f$ by
\[
T[f](t) \stackrel{def}{=} \mu \{x, \ x \in X,   \ |f(x)| \ge t  \}.
\]
Then the following estimate holds:
\[
T[f](t) \le \exp \left\{   - \sup_{p \in (A,B)} [p \ln(t/K) - p \ln \psi(p) ]   \right\}, \ t > 0.
\]
Under suitable additional assumptions, a converse estimate also holds,
up to a multiplicative constant.

\medskip
\noindent\emph{First example (sub-Weibull moment and tail bounds).}
Suppose that $\mu$ is a probability measure and let $m>0$. Define
$\psi_m(p)=p^{1/m}$ for $p\geq1$. If
\[
K_m:=\sup_{p\geq1}\frac{\|f\|_p}{p^{1/m}}\in(0,\infty),
\]
then Markov's inequality, optimized over $p$, implies
\[
T[f](t)\leq \exp\!\left[-\frac{1}{em}
\left(\frac{t}{K_m}\right)^m\right],
\qquad t\geq e^{1/m}K_m.
\]
Conversely, a tail bound of the form $T[f](t)\leq C\exp(-ct^m)$
for $t>0$, where $C,c>0$, implies
$\sup_{p\geq1}\|f\|_p/p^{1/m}<\infty$.
Thus moment growth of order $p^{1/m}$ and a sub-Weibull tail bound
are equivalent up to constants.

\medskip
\noindent\emph{Second example (an explicit bilateral power--logarithmic function).}
Let $X=\mathbb{R}^d$, $d\in\{1,2,\ldots\}$, and put
$r=\|x\|$. Fix $1<a<b<\infty$ and $\nu,\gamma\geq0$. Define,
for almost every $x\in\mathbb{R}^d$,
\begin{align*}
F(x)&=\mathbf{1}_{\{r<1\}}r^{-1/b}|\ln r|^{-\nu},\\
G(x)&=\mathbf{1}_{\{r>1\}}r^{-1/a}|\ln r|^{-\gamma},\\
H(x)&=F(x)+G(x).
\end{align*}
The values on the sphere $r=1$ may be chosen arbitrarily, since it
has Lebesgue measure zero. The exponent $-1/a$ in the outer term
is essential: using $-1/b$ in both terms would make the conditions
for integrability at zero and at infinity incompatible.

Write
\[
\sigma_{d-1}=\frac{2\pi^{d/2}}{\Gamma(d/2)},\qquad
v_d=\frac{\pi^{d/2}}{\Gamma(1+d/2)}=\frac{\sigma_{d-1}}{d}.
\]
For $ad<p<bd$ satisfying $\nu p<1$ and $\gamma p<1$,
polar coordinates and the change of variables $u=|\ln r|$ give
\begin{align*}
\|F\|_p^p
&=\sigma_{d-1}\int_0^\infty e^{-(d-p/b)u}u^{-\nu p}\,du
 =\sigma_{d-1}\frac{\Gamma(1-\nu p)}
 {(d-p/b)^{1-\nu p}},\\
\|G\|_p^p
&=\sigma_{d-1}\int_0^\infty e^{-(p/a-d)u}u^{-\gamma p}\,du
 =\sigma_{d-1}\frac{\Gamma(1-\gamma p)}
 {(p/a-d)^{1-\gamma p}}.
\end{align*}
Since the supports of $F$ and $G$ are disjoint up to a null set,
\[
\boxed{\quad
\|H\|_p^p=\sigma_{d-1}\left[
 \frac{\Gamma(1-\nu p)}{(d-p/b)^{1-\nu p}}
 +\frac{\Gamma(1-\gamma p)}{(p/a-d)^{1-\gamma p}}
 \right].\quad}
\]
In particular, to obtain finiteness for \emph{every}
$p\in(ad,bd)$, it is sufficient to assume
\[
0\leq\nu,\gamma<\frac{1}{bd}.
\]
Under these restrictions, the tail distribution
$T[H](t)=\operatorname{mes}\{x:|H(x)|\geq t\}$
satisfies the following asymptotics:
\begin{align*}
T[H](t)&\sim v_d\,a^{-a\gamma d}\,
 t^{-ad}|\ln t|^{-a\gamma d}, &&t\downarrow0,\\
T[H](t)&\sim v_d\,b^{-b\nu d}\,
 t^{-bd}(\ln t)^{-b\nu d}, &&t\to\infty.
\end{align*}
To see this, solving $r^{-1/a}(\ln r)^{-\gamma}=t$ as $t\downarrow0$
gives the outer radius
$r=t^{-a}[a\ln(1/t)]^{-a\gamma}(1+o(1))$.
Similarly, the solution near zero of
$r^{-1/b}|\ln r|^{-\nu}=t$ as $t\to\infty$ satisfies
$r=t^{-b}[b\ln t]^{-b\nu}(1+o(1))$.
When $\nu>0$ or $\gamma>0$, the possible additional contributions
from the singularities at $r=1$ are respectively
$O(t^{-1/\nu})$ and $O(t^{-1/\gamma})$ as $t\to\infty$;
they are of lower order under the stated parameter restrictions.
For the special case $\nu=\gamma=0$ the distribution is exact:
\[
T[H](t)=\begin{cases}
v_d t^{-ad},&0<t\leq1,\\
v_d t^{-bd},&t\geq1.
\end{cases}
\]

Now suppose that $f:X\to\mathbb{R}$ belongs to $G\psi(1,\infty)$.
For $K=\|f\|_{G\psi(1,\infty)}$, the definition gives
\[
\|f\|_p\le K\psi(p),\qquad p\in(1,\infty).
\]
No homogeneity of $U$ is assumed.
Define the following linear transformation of the generating function
$\psi$:
\[
\psi_{\alpha,\beta}(p) \stackrel{def}{=} \frac{p^{\alpha}}{(p-1)^{\beta}}\,\psi(p).
\]
It follows from (1.2) that
\begin{equation}\tag{1.7}
||Uf||_p \le C_0 K\frac{p^{\alpha}}{(p-1)^{\beta}}\,\psi(p),\quad p\in(1,\infty).
\end{equation}
Equivalently, we obtain the following result.

\medskip
\noindent\textbf{Proposition 1 (Grand Lebesgue space estimate).}
\begin{equation}\tag{1.8}
||Uf||_{G\psi_{\alpha,\beta}} \le C_0||f||_{G\psi}.
\end{equation}
Indeed, divide (1.7) by $\psi_{\alpha,\beta}(p)$ and take the supremum.
Here the target norm is interpreted by the same supremum formula,
even if the target weight does not have a positive infimum. If $\alpha
\geq\beta$, the target weight has a positive infimum whenever $\psi$ does.
In particular, for $\psi(p)=p^\theta$ with $\theta\geq0$ and
$(\alpha,\beta)=(2,1)$, the bound for $p\geq2$ is
$\|Uf\|_p\le 2C_0Kp^{\theta+1}$.

\vspace{4mm}
\section{Main result 2: H\"older space estimates}

Starting from (1.6), suppose, as before, that $f\in G\psi(1,\infty)$
for some generating function $\psi=\psi(p)$.
Introduce the notation $\delta:=\|x-y\|$ and define
\[
\omega(\delta) := \inf_{\lambda \in (0,1)} \left\{ \ \delta^{\lambda} \cdot s(\lambda) \cdot \psi(p(\lambda)) \ \right\}.
\]
Assume $p(\lambda)\in(1,\infty)$ for each $\lambda\in(0,1)$
and that the constant $C_3$ is independent of $\lambda$.
By (1.6) and the definition of the GLS norm, we obtain
\begin{equation}\tag{1.9}
|V[f](x)-V[f](y)| \le C_3 \ s(\lambda) \cdot ||f||_{G\psi}  \cdot \psi(p(\lambda)) \cdot ||x - y||^{\lambda},
\end{equation}
Taking the infimum over $\lambda\in(0,1)$ yields
\[
|V[f](x)-V[f](y)| \le C_3    \cdot ||f||_{G\psi} \cdot \omega(\|x-y\|),  \ C_3 = \const < \infty.
\]
Set $a(\lambda)=s(\lambda)\psi(p(\lambda))$ and
$c_*:=\inf_{0<\lambda<1}a(\lambda)$. For every $\delta>0$,
$\delta^\lambda\geq\min(1,\delta)$, so
$\omega(\delta)\geq c_*\min(1,\delta)$.
If $c_*=0$, then also $\omega(\delta)=0$ for all $\delta>0$,
since $\delta^\lambda\leq\max(1,\delta)$; the preceding pointwise
bound then forces $V[f]$ to be constant on $X$.
If $c_*>0$, then $\omega$ is positive on $(0,\infty)$.
It is nondecreasing and concave, as the infimum of nondecreasing
concave functions. It tends to zero as $\delta\downarrow0$, by
comparison with any fixed exponent $\lambda\in(0,1)$.
Thus $\omega(0):=0$ defines a continuous modulus of continuity.

\medskip
\noindent\textbf{Proposition 2 (H\"older-type estimate).}
Under (1.6), if $c_*>0$, then
\begin{equation}\tag{1.10}
\sup_{x,y\in X,\ x\ne y} \frac{| V[ f] (x)  - V [f](y)|}{\omega(\|x-y\|)}  \le C_3    \cdot ||f||_{G\psi}.
\end{equation}
If $c_*=0$, the corresponding conclusion is that $V[f]$ is constant.
This proves the proposition.

\medskip
\noindent\emph{Example (logarithmic modulus).}
Under (1.5), take $\psi(p)=p^\theta$, $\theta\geq0$, and put
$k=\gamma+q\theta>0$. For $0<\delta<e^{-k}$,
writing $h=1-\lambda$ and $L=\ln(1/\delta)$ gives
\[
\inf_{0<h<1}\delta^{1-h}h^{-k}
=\delta\inf_{0<h<1}e^{Lh}h^{-k}
=\delta\left(\frac{eL}{k}\right)^k.
\]
The minimum is attained at $h=k/L$. Consequently,
\[
|V[f](x)-V[f](y)|
\leq C C_2^\theta\|f\|_{G\psi}\,
\delta\left(\frac{e\ln(1/\delta)}{k}\right)^k,
\qquad 0<\delta<e^{-k}.
\]
This consequence of (1.5) makes the dependence of the modulus
on the moment-growth exponent explicit.

\vspace{4mm}
\section{Concluding remarks}

It would be of interest to extend the results obtained here to more
general estimates, including those arising from nonlinear partial
differential equations, and to investigate further applications in
hydrodynamics.

\vspace{4mm}
\noindent{\scshape Acknowledgements.}
M.\,R. Formica is a member of the Gruppo Nazionale per l'Analisi Matematica,
la Probabilit\`a e le loro Applicazioni (GNAMPA) of the Istituto Nazionale
di Alta Matematica (INdAM), as well as the UMI group ``Teoria
dell'Approssimazione e Applicazioni (T.A.A.).'' She is partially supported
by the INdAM-GNAMPA project ``Risultati di regolarit\`a per PDEs in spazi
di funzione non-standard,'' CUP E53C22001930001.

\medskip
\noindent\textsc{Use of AI assistance.}
ChatGPT was used during revision to assist with language editing,
mathematical checking, and the formulation of clarifications and examples.

\end{document}